\documentclass[letterpaper,onecolumn]{IEEEtran}
\usepackage[T1]{fontenc}
\usepackage[utf8]{inputenc}
\usepackage{amssymb,amsmath,latexsym,amsthm}
\usepackage[shortlabels]{enumitem}
\usepackage{booktabs,array}
\usepackage[dvipsnames]{xcolor}
\usepackage{tikz}
\usetikzlibrary{arrows.meta}
\usepackage{authblk,marvosym}
\IfFileExists{bbold.sty}{%
  \usepackage{bbold}
  \newcommand{\one}{\mathbb{1}}%
}{%
  \newcommand{\one}{\mathbf{1}}%
}
\usepackage{url}
\usepackage[colorlinks=true,citecolor=blue,linkcolor=blue,urlcolor=blue,
            bookmarks,bookmarksopen,bookmarksdepth=2,backref=page,breaklinks,
            pdfencoding=auto,psdextra,hyperfootnotes=false]{hyperref}
\usepackage{bookmark}
\bookmarksetup{numbered,open}
\hypersetup{
  pdftitle={Cubic Homogeneous Bent Functions with Charnes-Rötteler-Beth Symmetry},
  pdfauthor={Megan du Preez, Brandon Goodell, Lukas Kölsch, Cooper O'Kuhn,
             Freeman Slaughter, Kovid Tandon, Divyesh Vaghasiya}
}

\renewcommand*{\backref}[1]{}
\renewcommand*{\backrefalt}[4]{%
  \ifcase #1 (Not cited.)%
  \or (Cited on page~#2.)%
  \else (Cited on pages~#2.)%
  \fi}

\makeatletter
\long\def\@makecaption#1#2{%
  \vskip\abovecaptionskip
  \begingroup
    \normalfont\normalsize
    \sbox\@tempboxa{#1: #2}%
    \ifdim\wd\@tempboxa>\hsize
      \noindent #1: #2\par
    \else
      \global\@minipagefalse
      \hb@xt@\hsize{\hfil\box\@tempboxa\hfil}%
    \fi
  \endgroup
  \vskip\belowcaptionskip}
\makeatother

\theoremstyle{plain}
\newtheorem{theorem}{Theorem}[section]
\newtheorem{lemma}[theorem]{Lemma}
\newtheorem{proposition}[theorem]{Proposition}
\theoremstyle{definition}
\newtheorem{conjecture}[theorem]{Conjecture}
\newtheorem{definition}[theorem]{Definition}
\numberwithin{theorem}{section}
\numberwithin{equation}{section}
\numberwithin{table}{section}
\numberwithin{figure}{section}

\colorlet{ink}{black}
\colorlet{accent}{blue!75!black}
\newcommand{\F}{\mathbb F}
\newcommand{\B}{\mathbb F_2}
\newcommand{\Zq}{\mathbb Z/q\mathbb Z}
\newcommand{\X}{\mathcal X}
\newcommand{\Y}{\mathcal Y}
\newcommand{\T}{\mathcal T}
\newcommand{\A}{\mathcal A}
\newcommand{\MM}{\mathcal M^{\#}}
\newcommand{\pair}[2]{\langle #1,#2\rangle}
\newcommand{\gen}[1]{\langle #1\rangle}
\newcommand{\ind}[1]{\one_{#1}}
\newcommand{\disj}{\mathbin{\dot\cup}}
\newcommand{\CRB}{Charnes--R\"otteler--Beth}
\DeclareMathOperator{\wt}{wt}
\DeclareMathOperator{\ord}{ord}
\DeclareMathOperator{\rank}{rank}
\DeclareMathOperator{\rad}{rad}
\DeclareMathOperator{\supp}{supp}
\DeclareMathOperator{\Aut}{Aut}
\DeclareMathOperator{\Span}{span}
\DeclareMathOperator{\Orb}{Orb}

\title{Cubic Homogeneous Bent Functions with Charnes-R\"otteler-Beth Symmetry}
\author[1]{Megan du Preez}
\author[2,3]{Brandon Goodell}
\author[4]{Lukas K\"olsch}
\author[4]{Cooper O'Kuhn}
\author[4,\Letter]{Freeman Slaughter}
\author[5]{Kovid~Tandon}
\author[4]{Divyesh Vaghasiya}

\affil[1]{University of Texas at Tyler, Tyler TX, USA}
\affil[2]{Cypher Stack}
\affil[3]{Metropolitan State University of Denver, Denver CO, USA}
\affil[4]{University of South Florida, Tampa FL, USA}
\affil[5]{Purdue University, West Lafayette IN, USA}

\affil[\Letter]{\href{mailto:fslaughter@usf.edu}{\nolinkurl{fslaughter@usf.edu}}}

\begin{document}
\maketitle

\begin{abstract}
For every integer $n\ge2$, we construct a homogeneous cubic bent function on $4n$ variables
invariant under a permutation with cycles of lengths $2$ and $4n-2$, which affirmatively resolves the Charnes-R\"otteler-Beth conjecture.
Pairing opposite coordinates of the long cycle reduces bentness to the invertibility of
$S$ and $S+S^{-1}$, where $S$ is the cyclic shift on the even-weight subspace of length $2n-1$.
The construction gives an affine family of dimension $\lceil 2n(n-1)/3\rceil$.
For $n\ge3$ this family contains two functions with the same number of monomials
that are inequivalent under extended-affine transformations.

We also study solutions that split into two interleaved copies of a cyclically invariant cubic.
Quadratic-residue and duadic codes yield infinite families of such solutions.
Exhaustive searches exclude this decomposition at $n=6$ and $7$.
In $24$ variables we determine all $128$ solutions fixed by the multiplier $3$ and
identify the $32$ that arise from the cyclic construction in the given coordinates.
In $28$ variables we exhibit an $884$-term solution and explain why four restricted searches miss it.
\end{abstract}

\begingroup
  \renewcommand{\thefootnote}{}
  \footnotetext{This work was partially supported by the National Science Foundation
    under grant DMS-2342254 and by Power Up Privacy.}
\endgroup

\section{Introduction}\label{sec:intro}
Invariance under a coordinate permutation forces the monomials of a Boolean function to occur
in complete orbits. Bentness constrains its Walsh spectrum. Can a homogeneous cubic satisfy both
conditions when the permutation has two cycles of lengths $2$ and $4n-2$?

Write $\B=\{0,1\}$ for the field with two elements. For $f\colon\B^m\to\B$, define its Walsh transform by
\[
 W_f(v)=\sum_{x\in\B^m}(-1)^{f(x)+v\cdot x}.
\]
The function is \emph{bent} if $|W_f(v)|=2^{m/2}$ for every $v$, which requires $m$ to be even.
It is \emph{homogeneous cubic} if its algebraic normal form (ANF), the unique squarefree polynomial
representing it over $\B$, is nonzero and consists entirely of terms of degree three.
The \emph{ANF weight} counts the monomials.
Their supports form the edges of the \emph{monomial hypergraph} on the variables.

Rothaus introduced bent functions in the study of nonlinearity~\cite{Rothaus}.
Their supports are Hadamard difference sets in elementary abelian
$2$-groups~\cite{Dillon,CarletBook}.
Qu, Seberry, and Pieprzyk found homogeneous cubic examples in six
variables~\cite{QuSeberryPieprzyk}.
Seberry, Xia, and Pieprzyk gave a construction in every even dimension at least
ten~\cite[Theorem~8]{SeberryXiaPieprzyk}.
Charnes, R\"otteler, and Beth used direct sums of examples in six, eight, and ten variables
to prove existence in every even dimension at least six~\cite[Theorem~5, p.~150]{CharnesRoettelerBeth}.
They then conjectured that one can also prescribe the following cyclic
symmetry~\cite[Conjecture~1, p.~150]{CharnesRoettelerBeth}.

\begin{conjecture}[\CRB]\label{conj:crb}
For every $n\ge 2$, there exists a homogeneous cubic bent function on $4n$ variables invariant
under the cyclic group $C_{4n-2}=\gen{\sigma_n}$, where
\begin{equation}\label{eq:crb}
 \sigma_n=(a\ b)(z_0\ z_1\ \cdots\ z_{4n-3}).
\end{equation}
\end{conjecture}

The original statement leaves the range of $n$ implicit. To see why $n=1$ is impossible, recall
that a homogeneous cubic vanishes on inputs of weight below three~\cite[Theorem~8, p.~152]{CharnesRoettelerBeth}.
In four variables its support therefore has size at most five, whereas $|W_f(0)|=4$ forces a bent
function to have weight six or ten.

Charnes, R\"otteler, and Beth exhibit solutions for $n=2$ and $3$ and report a successful
computer search for $n=4$~\cite[pp.~148, 150]{CharnesRoettelerBeth}.
Their catalogue gives a $16$-variable example~\cite{Catalogue}.

\subsection{Results and approach}
Theorem~\ref{thm:all} proves Conjecture~\ref{conj:crb} for every $n\ge2$.
The construction works for every odd $q=2n-1\ge3$, including composite $q$.
The main idea is to pair coordinates separated by $q$ steps in the long cycle.
The pair sums, together with $a+b$, label the cosets on which the function is affine.

We begin with a more restrictive question. Can a solution be assembled from two copies of a
homogeneous cubic bent function on $q+1$ variables fixed by a $q$-cycle?
We call such a function a \emph{seed of length $q$}.

\begin{theorem}[Interleaving and finite searches]\label{thm:main}
Seeds of length $q$ exist in each of the following cases.
\begin{enumerate}
\item $q$ is a prime congruent to $7$ modulo $8$.
\item $q=p^e$ with $e\ge1$, where $p$ is an odd prime for which $\ord_p(2)$ is odd and
divisible by three, or $p\in\{89,233\}$.
\item $q=9$ or $15$.
\end{enumerate}
In the first two cases the seeds belong to the completed Maiorana--McFarland class and have
$\Gamma$-rank $2q+2$. Their interleavings have $\Gamma$-rank $4q+2$.
There is no seed of length $11$ or $13$.
\end{theorem}

Sections~\ref{sec:lift} and~\ref{sec:criterion} reduce the construction of seeds to choosing a
function on a cyclic code that cancels all ANF coefficients below degree three.
Section~\ref{sec:qr} uses intersections of translates of a Paley difference set.
Section~\ref{sec:duadic} expresses the same condition in Fourier coordinates as a parity constraint
on triples.

Section~\ref{sec:finite} shows where interleaving fails. The direct search in $24$ variables
suggests the choice of subspace used in Section~\ref{sec:all}.
Readers interested in the existence proof can proceed directly to Section~\ref{sec:all}.

\section{Interleaving and the rank of a cubic}\label{sec:lift}
\subsection{A cyclic action on disjoint copies}
\begin{figure}[!ht]
\centering
\begin{tikzpicture}[x=1.27cm,y=.79cm,>=Stealth,
 every node/.style={font=\small},p/.style={draw=ink!65,fill=ink!4,rounded corners=2pt,minimum width=1.00cm,minimum height=.52cm},
 q/.style={p,draw=accent!80,fill=accent!5}]
 \node[anchor=east,text=ink] at (-.57,1) {Copy 1};
 \node[anchor=east,text=accent] at (-.57,0) {Copy 2};
 \node[p] (a) at (0,1) {$a$}; \node[q] (b) at (0,0) {$b$};
 \draw[<->,ink] (a.south)--(b.north);
 \draw[black!32] (.6,-.45)--(.6,1.45);
 \foreach \i/\j/\even/\odd in {1.25/1/0/1,2.55/2/2/3,3.85/3/4/5,6.45/4/{2q-2}/{2q-1}}{
   \node[p] (E\j) at (\i,1) {$z_{\even}$};
   \node[q] (O\j) at (\i,0) {$z_{\odd}$};
   \draw[->,ink] (E\j.south)--(O\j.north);
 }
 \draw[->,accent] (O1.east)--(E2.west);
 \draw[->,accent] (O2.east)--(E3.west);
 \node at (5.15,1) {$\cdots$}; \node at (5.15,0) {$\cdots$};
 \draw[accent,->,rounded corners=6pt] (O4.east) -- (7.13,0) -- (7.13,1.74) -- (1.25,1.74) -- (E1.north);
\end{tikzpicture}
\caption{The two copies in~\eqref{eq:double}.
The arrows show the transposition and selected steps of the long cycle.
The return from $z_{2q-1}$ to $z_0$ shifts the arguments of the first copy by one position.}
\label{fig:lift}
\end{figure}
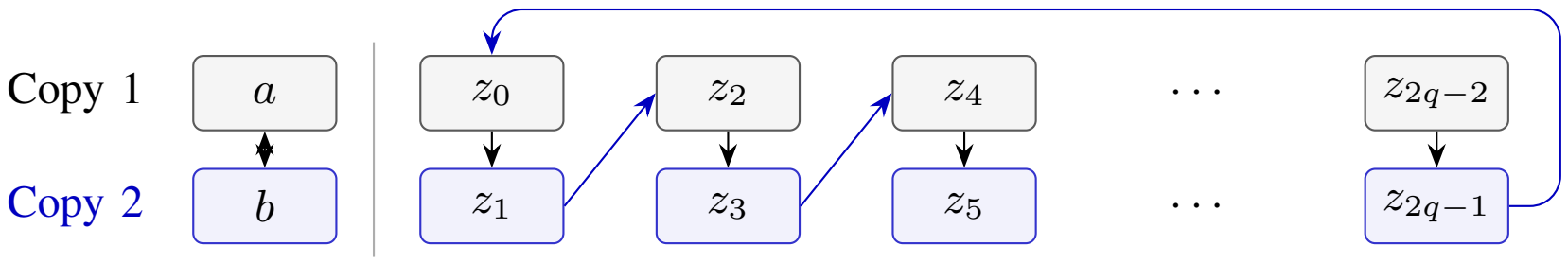

If $h(a,z)$ is a seed, its two-copy interleaving is
\begin{equation}\label{eq:double}
 F(a,b,z)=h(a,z_0,z_2,\ldots,z_{2q-2})
          +h(b,z_1,z_3,\ldots,z_{2q-1}).
\end{equation}
As Figure~\ref{fig:lift} illustrates, one application of $\sigma_n$ takes the first summand to the
second.
It takes the second back to the first with a cyclic shift of its $q$ arguments.
This last shift explains the symmetry required of a seed.
The same argument works for any number of copies.

\begin{proposition}[Interleaving]\label{prop:lift}
Let $h$ be a seed of odd length $q$ and let $r\ge2$. The function
\[
 H=\sum_{c=0}^{r-1} h(a_c,z_c,z_{c+r},\ldots,z_{c+(q-1)r})
\]
is homogeneous cubic and bent on $r(q+1)$ variables. It is fixed by
\[
 (a_0\ \cdots\ a_{r-1})(z_0\ \cdots\ z_{rq-1}),
\]
a permutation of order $rq$. Its group of coordinate permutations contains
$\Aut_{\mathrm{perm}}(h)\wr S_r$, in particular $C_q\wr S_r$.
\end{proposition}
\begin{proof}
The $r$ summands have disjoint variable sets.
Their cubic monomials remain distinct, and the Walsh transform factors over the blocks, as in the
direct-sum construction~\cite[Theorem~2]{SeberryXiaPieprzyk}.
Its magnitude is $(2^{(q+1)/2})^r$.
The displayed permutation advances each block to the next and shifts the cyclic arguments by one on
returning to block zero.
Independent automorphisms within the blocks and all permutations of the blocks fix $H$.
They generate the stated wreath product.
\end{proof}

\subsection{A rank calculation in the original coordinates}
For $v\in\B^m$ set $D_v f(x)=f(x+v)+f(x)$. The third derivative of a cubic is independent of $x$. Write
\[
 T_f(u,v,w)=D_uD_vD_w f(0),\qquad
 \rad T_f=\{u:T_f(u,v,w)=0\text{ for all }v,w\}.
\]
The radical consists of the directions in which the first derivative is affine.
Its dimension is invariant under extended-affine (EA) equivalence, which allows invertible affine
changes of input and addition of an affine output function.
Indeed, only the linear part of the input change acts on $T_f$.

The $\Gamma$-rank of $f$, denoted by $\Gamma(f)$, is the binary rank of the incidence matrix of the
translates of its graph.
For nonconstant $f$ it equals the dimension of the span of its translates~\cite[Theorem~2.3]{PolujanPott}.
Indeed, the incidence rows are $f(x+a)+y+1+b$ for $a\in\B^m$ and $b\in\B$.
Restricting to $y=0$ gives the translate span, which contains $1$ by differentiation
along the variables of a highest-degree monomial. This restriction is injective on the row
span. A sum of an even number of rows is independent of $y$, and a sum of an odd number
retains that monomial after restriction.
\begin{lemma}\label{lem:rank}
If $f$ is homogeneous cubic on $\B^m$ and $d=\dim\rad T_f$, then
\begin{equation}\label{eq:rank}
 \Gamma(f)=2+2(m-d).
\end{equation}
\end{lemma}
\begin{proof}
Translations by coordinate vectors have the form $I+D_{e_i}$.
Thus the translate span is generated by $f$ and its iterated coordinate derivatives.
The first derivatives are homogeneous quadratics with coefficient matrix
$B_3(f)_{i,\{j,k\}}=T_f(e_i,e_j,e_k)$ for $j<k$.
This is Hou's matrix in the notation of~\cite[Sec.~7, p.~151]{CharnesRoettelerBeth}.
Its left kernel is $\rad T_f$, so $r_3(f)=\rank B_3(f)=m-d$.
Second derivatives are linear forms whose coefficient matrix is the transpose.
Third derivatives span the constants.
The four degrees contribute independently.
\end{proof}
Radical dimensions add under direct sums. In particular,
$\Gamma(h^{\oplus r})=r\Gamma(h)-2r+2$, in agreement with~\cite[Corollary~3.4]{PolujanPott}.

\section{A seed criterion for pairs of cyclic codes}\label{sec:criterion}
The Maiorana--McFarland construction gives a bent function of the form
$\pair{u}{\pi(v)}+g(v)$ whenever the pairing is perfect and $\pi$ is a permutation between spaces of
the same dimension~\cite{CarletBook}.
Summing first over $u$ leaves exactly one $v$ for each frequency on the first block.
The EA closure of this family is the \emph{completed Maiorana--McFarland class} $\MM$.
An invertible linear change of variables preserves bentness, but it can introduce terms of smaller
degree in the ANF.
We choose $g$ to cancel exactly those terms.

\subsection{The projected coordinate vectors}
Let $q\ge3$ be odd, $s=(q-1)/2$, and let $\one$ be the all-one vector in $\B^q$.
The dot product restricts to a nondegenerate alternating form on
\[
 U=\one^\perp=\{z\in\B^q:\ell(z)=0\},\qquad \ell(z)=\sum_i z_i.
\]
Indeed, $\pair{z}{z}=\ell(z)$ and $U^\perp=\gen{\one}$ meets $U$ trivially. Suppose
\begin{equation}\label{eq:split}
 U=\X\oplus\Y,\qquad \X\perp\X,\qquad \Y\perp\Y,
 \qquad \rho\X=\X,\quad \rho\Y=\Y,
\end{equation}
where $\rho e_i=e_{i+1}$ and indices are taken modulo $q$.
Each summand is totally isotropic, so has dimension at most $s$.
Their dimensions sum to $2s$, hence both are Lagrangian, meaning totally isotropic of dimension $s$.
The pairing between $\X$ and $\Y$ is perfect.

Every $z\in\B^q$ now has a unique decomposition
\begin{equation}\label{eq:components}
 z=x(z)+y(z)+\ell(z)\one,\qquad x(z)\in\X,\quad y(z)\in\Y.
\end{equation}
The two projections are linear and commute with $\rho$.
Put $x_i=x(e_i)$, $y_i=y(e_i)$, so $x_i+y_i=\one+e_i$.
The following identities explain why the two code constructions will require the same interpolation
values.

\begin{lemma}\label{lem:frame}
Write $\delta=s\bmod2$. For all $i$ and all $j\ne i$,
\[
 \pair{x_i}{y_i}=\delta,\qquad
 \pair{x_i+x_j}{y_i+y_j}=1.
\]
There is a unique $\varepsilon\in\{1,-1\}$ such that
$\pair{x_i}{\rho^\varepsilon y_i}=1+\delta$ for every $i$.
\end{lemma}
\begin{proof}
The scalar $b_d=\pair{x_i}{y_{i+d}}$ is independent of $i$. For $d\ne0$, isotropy gives
\[
 b_d+b_{-d}=\pair{\one+e_i}{\one+e_{i+d}}=1.
\]
Since $\sum_i y_i=y(\one)=0$, summing the $b_d$ over all $d$ yields $0=b_0+s$ in $\B$.
The two diagonal terms cancel in the pairing of the pairwise sums.
Finally, $b_1+b_{-1}=1$ determines the sign.
\end{proof}

\subsection{Separating bentness from homogeneity}
\begin{theorem}[Seed criterion]\label{thm:criterion}
Assume~\eqref{eq:split} and choose $\varepsilon$ as in Lemma~\ref{lem:frame}.
Let $\Theta\colon\Y\to\B$ be shift-invariant of degree at most three and satisfy
\begin{equation}\label{eq:interpolation}
 \Theta(0)=0,\qquad \Theta(y_i)=\delta,\qquad
 \Theta(y_i+y_j)=1\quad(i\ne j).
\end{equation}
With $x=x(z)$ and $y=y(z)$ define
\begin{equation}\label{eq:seed}
 \begin{aligned}
 C(z)&=\pair{x}{y}+\Theta(y),\\
 Q(z)&=\pair{x}{(I+\rho^\varepsilon)y}+\ell(z),\\
 h(a,z)&=C(z)+aQ(z).
 \end{aligned}
\end{equation}
Then $h$ is a seed of length $q$ in $\MM$, with
$\rad T_h=\gen{(0,\one)}$ and $\Gamma(h)=2q+2$.
\end{theorem}

\begin{proof}
\emph{Bentness.}
Write $t=\ell(z)$. In the linear coordinates of~\eqref{eq:components},
\begin{equation}\label{eq:mm}
 h=\pair{x}{\rho^{\varepsilon a}y}+ta+\Theta(y)
   =\big\langle (x,t),(\rho^{\varepsilon a}y,a)\big\rangle+\Theta(y).
\end{equation}
The map $(y,a)\mapsto(\rho^{\varepsilon a}y,a)$ permutes $\Y\times\B$.
In the Walsh sum, summation over $(x,t)$ therefore leaves exactly one choice of $(y,a)$, with
magnitude $2^{s+1}$.
This also proves membership in $\MM$.

\emph{Homogeneity and symmetry.}
In the original coordinates $C$ has degree at most three.
Lemma~\ref{lem:frame} and~\eqref{eq:interpolation} give
$C(0)=C(e_i)=C(e_i+e_j)=0$ for $i\ne j$.
Evaluating a squarefree polynomial on these vectors determines its coefficients of degrees zero,
one, and two successively.
Thus only cubic monomials can occur in $C$.
Likewise $Q$ has degree at most two, $Q(0)=0$, and
\[
 Q(e_i)=\delta+(1+\delta)+1=0.
\]
It is nonzero since $Q(\one)=1$.
Consequently $h$ is homogeneous of degree exactly three.
The projections commute with the cyclic shift, and the shift preserves the dot product, $\ell$, and
$\Theta$.
This proves the required symmetry.

\emph{Rank.}
Put $B=I+\rho^\varepsilon$.
The only vectors fixed by $\rho^\varepsilon$ are constant, so $B$ is invertible on $\Y$.
The cubic part in the split coordinates is
$a\pair{x}{By}+\Theta_3(y)$, where $\Theta_3$ denotes the degree-three part in any fixed basis of
$\Y$.
In the derivative along $(u,\tau,v,b)$, the mixed quadratic terms are
\[
 b\pair{x}{By}+a\pair{u}{By}+a\pair{x}{Bv}.
\]
The derivative of $\Theta$ contributes only terms in $y$.
Thus an affine derivative forces $b=0$, $u=0$, and $v=0$.
The $t$-direction gives the affine derivative $a$ and corresponds to $(0,\one)$ in the original
coordinates.
Apply Lemma~\ref{lem:rank} with $m=q+1$ and $d=1$.
\end{proof}

\subsection{The two Walsh supports and the associated codes}
Fixing $a$ in~\eqref{eq:mm} gives a bent function of $(x,y)$ plus the term $ta$.
In the original $q$ coordinates, summing first over $t$ gives
\[
 \big|W_{C+aQ}(v)\big|=
 \begin{cases}
  2^{(q+1)/2}, & v\cdot\one=a,\\
  0, & v\cdot\one\ne a.
 \end{cases}
\]
Thus $C$ and $C+Q$ are semi-bent, with Walsh supports on complementary cosets of $\one^\perp$.
The last coordinate $a$ selects between them.

The codes $\X$ and $\Y$ in~\eqref{eq:split} have length $q$.
Two further codes, both of length $2^{q+1}$, arise from $h$.
The evaluation code
\[
 \mathcal C(h)=
 \{(u h(w)+v\cdot w+c)_{w\in\B^{q+1}}:
             u,c\in\B,\ v\in\B^{q+1}\}
\]
has parameters $[2^{q+1},q+3,2^q-2^{(q-1)/2}]$.
Indeed, $h$ is independent of the affine functions, and adding an affine function to $h$ gives
weight $2^q\pm2^{(q-1)/2}$ by the Walsh formula.
These parameters depend only on the dimension and bentness.
The span of translates has dimension $\Gamma(h)=2q+2$ by Theorem~\ref{thm:criterion}.
Its dimension can distinguish bent functions with the same evaluation-code parameters.

\section{Seeds from quadratic-residue codes}\label{sec:qr}
Let $q\equiv7\pmod8$ be prime.
Write $R$ and $N$ for the nonzero squares and nonsquares in $\F_q$, respectively, and let $\chi$ be
the quadratic character with $\chi(0)=0$.
Since $2\in R$ and $-1\in N$, doubling preserves $R$ and negation interchanges $R$ and $N$.
Put
\[
 P=\{0\}\cup R,\qquad M=\{0\}\cup N=-P,\qquad
 y_i=\ind{i+P},\qquad x_i=\ind{i+M}.
\]
The spans $\Y=\Span\{y_i\}$ and $\X=\Span\{x_i\}$ are the even-like binary quadratic-residue codes
of length $q$~\cite[Ch.~16]{MacWilliamsSloane1977}.
We derive the properties needed for the seed directly from these incidence vectors.

\subsection{The Paley intersection numbers}
\begin{lemma}\label{lem:paley}
For $d\ne0$,
\[
 |P\cap(d+P)|=|M\cap(d+M)|=\frac{q+1}{4},\qquad
 |M\cap(d+P)|=\frac{q+1}{4}+\ind{M}(d).
\]
The two codes satisfy~\eqref{eq:split}, and the projections of~\eqref{eq:components} have the
indicated columns $x_i,y_i$.
In Lemma~\ref{lem:frame} one has $\delta=1$ and $\varepsilon=1$.
\end{lemma}
\begin{proof}
For the Paley difference-set calculation~\cite[Ch.~VI]{DesignTheory}, use
$2\ind{P}(u)=1+\chi(u)+\ind{\{0\}}(u)$ over the integers.
The substitution $u\mapsto u/(u-d)$ on $u\ne d$ gives
$\sum_u\chi(u)\chi(u-d)=-1$.
On multiplying the two indicators, the exceptional terms at $0$ and $d$ contribute
$2+\chi(d)+\chi(-d)=2$.
Hence $4|P\cap(d+P)|=q-1+2$.
Negating gives the same count for $M$.
Since $d+P$ is the complement of $d+M$ with $d$ added back, the cross-intersection formula follows.

The generators have weight $(q+1)/2$, divisible by four, and distinct generators of the same code
have even intersection.
Both codes are therefore self-orthogonal and doubly even, the latter by the identity
\[
 \wt(u+v)=\wt(u)+\wt(v)-2|\supp(u)\cap\supp(v)|.
\]
Their sum contains every $x_i+y_i=\one+e_i$, and these vectors span $U$.
The dimension argument following~\eqref{eq:split} proves complementarity.
Finally, $\pair{x_i}{y_j}=\ind{M}(j-i)$ in $\B$, including $j=i$ because $P\cap M=\{0\}$.
Since $1\in R$, the positive shift has the required pairing zero.
\end{proof}

\subsection{The weight form and its correction}
For a doubly even binary code, the weight form
\[
 \theta(y)=\frac{\wt(y)}4\bmod 2
\]
occurs in the theory of code loops~\cite{Griess1986,Vojtechovsky}.
It is invariant under coordinate permutations preserving the code.
The weight of a binary sum has an inclusion--exclusion expansion in which a $k$-fold intersection
has coefficient $(-2)^{k-1}$.
After division by four the terms with $k\ge4$ vanish modulo two.
In particular, $\deg\theta\le3$ and
\begin{equation}\label{eq:triple}
 D_uD_vD_w\theta(0)=|\supp(u)\cap\supp(v)\cap\supp(w)|\bmod2.
\end{equation}
Lemma~\ref{lem:paley} gives $\wt(y_i)=\wt(y_i+y_j)=(q+1)/2$ for $i\ne j$. Hence
\begin{equation}\label{eq:weightvalues}
 \theta(y_i)=\theta(y_i+y_j)=\frac{q+1}{8}\bmod2.
\end{equation}
For $q\equiv7\pmod{16}$ these are exactly the values in~\eqref{eq:interpolation}.
For $q\equiv15\pmod{16}$ both values are zero.
We correct them by a cyclic cubic on the code.

For $\lambda\in\F_q\setminus\{0,1\}$ define
\begin{align}
 \psi_\lambda(w)&=\sum_{d\in R}\sum_{i\in\F_q}
              w_iw_{i+d}w_{i+\lambda d},\label{eq:psi}\\
 N_\lambda&=|P\cap(P-1)\cap(P-\lambda)|.\label{eq:N}
\end{align}
The affine permutations $i\mapsto ci+b$, $c\in R$, preserve $\psi_\lambda$.
They also permute the $y_i$ and act transitively on unordered pairs of distinct indices, since
exactly one of $j-i$ and $i-j$ lies in $R$.

\begin{lemma}\label{lem:correction}
For $i\ne j$, $\psi_\lambda(y_i)=\psi_\lambda(y_i+y_j)=N_\lambda\bmod2$.
\end{lemma}
\begin{proof}
At $y_0$ each $d\in R$ contributes $N_\lambda\bmod2$ by scaling the indices by $d^{-1}$.
There are $(q-1)/2$ such $d$, an odd number.
Translation gives the result for all $y_i$.

For the pairwise sums, consider a single squarefree cubic monomial $m(w)=w_rw_sw_t$.
Since $\sum_j y_j=0$, we have
\[
 \sum_{i\ne j}(y_i)_r(y_i)_s(y_j)_t
   =\sum_i(y_i)_r(y_i)_s(y_i)_t.
\]
In $\sum_{i<j}m(y_i+y_j)$ each pure term occurs $q-1$ times.
The remaining terms group into three sums of the displayed type, one for each choice of the single
coordinate from $y_j$.
Thus
$\sum_{i<j}m(y_i+y_j)=\sum_i m(y_i)$ in $\B$.
By linearity the identity holds for $\psi_\lambda$.
Each side is a sum of equal values by transitivity, and both $\binom q2$ and $q$ are odd.
The common values agree.
\end{proof}

\begin{lemma}\label{lem:lambda}
Let
\[
 \A_q=\{\mu:\chi(\mu)=-1,\ \chi(\mu-1)=1\},\qquad
 \Lambda_q=\{\mu\in\A_q:N_\mu\ \text{is odd}\}.
\]
Then $|\A_q|=(q+1)/4$ and $|\Lambda_q|=(q+1)/8$.
\end{lemma}
\begin{proof}
The set $\A_q=N\cap(1+R)$ has size $(q+1)/4$ by Lemma~\ref{lem:paley} with $d=1$, since neither $0$
nor $1$ belongs to $M\cap(1+P)$.
The involution $\mu\mapsto1-\mu$ preserves $\A_q$ and has no fixed point there, as $1/2$ is a
square.

For $\mu\in\A_q$, the substitution $x\mapsto-x-1$ identifies $N_{1-\mu}$ with the number of $x$ for
which $x,x+1,x+\mu$ all belong to $M$.
At $x=0,-1,-\mu$ the two nonzero entries have opposite characters.
Each of these exceptional points contributes zero to both counts.
Elsewhere, membership of the three entries in a common set $P$ or $M$ has indicator
\[
 \frac{1+\chi(x)\chi(x+1)+\chi(x)\chi(x+\mu)+
             \chi(x+1)\chi(x+\mu)}{4}.
\]
Each character product sums to $-1$ over the field.
Removing the three exceptional points removes one contribution of $-1$ and two zeros from each sum.
Therefore
\[
 N_\mu+N_{1-\mu}=(q-3)/4,
\]
which is odd. Exactly one member of each pair belongs to $\Lambda_q$.
\end{proof}

\begin{theorem}[Quadratic-residue seeds]\label{thm:qr}
For every prime $q\equiv7\pmod8$, choose $\lambda\in\Lambda_q$ and use the two Paley codes above.
Then~\eqref{eq:seed} with $\varepsilon=1$ and
\[
 \Theta(y)=
 \begin{cases}
 \theta(y),& q\equiv7\pmod{16},\\
 \theta(y)+\psi_\lambda(y),& q\equiv15\pmod{16}
 \end{cases}
\]
gives a seed of length $q$ with $\Gamma$-rank $2q+2$.
\end{theorem}
\begin{proof}
Lemma~\ref{lem:lambda} guarantees a choice of $\lambda$.
Equation~\eqref{eq:weightvalues} and Lemma~\ref{lem:correction} give~\eqref{eq:interpolation} with
$\delta=1$.
Apply Theorem~\ref{thm:criterion}.
\end{proof}

\subsection{Coefficients and examples}
The seed can also be written directly in the $z$ coordinates.
Let $e_3$ denote the elementary symmetric polynomial of degree three, and put
\[
 E_q=\{1\le d\le(q-1)/2:\chi(d^2-1)=-1\}.
\]
\begin{proposition}\label{prop:incidence}
For the seed in Theorem~\ref{thm:qr},
\begin{align*}
 C(z)&=\sum_{t\in\F_q} e_3\bigl((z_{t-d})_{d\in P}\bigr)
                   +\eta\,\bigl[\psi_\lambda(y(z))\bigr]_3,\\
 Q(z)&=\sum_{d\in E_q}\sum_{i\in\F_q}z_i z_{i+d},
 \qquad |E_q|=(q-3)/4,
\end{align*}
where $\eta=0$ for $q\equiv7\pmod{16}$ and $\eta=1$ for $q\equiv15\pmod{16}$.
Here $[\,\cdot\,]_3$ keeps only degree-three terms after squarefree reduction in the $z$
coordinates.
\end{proposition}
\begin{proof}
Since $C$ is homogeneous cubic, it equals its degree-three part.
The pairing is at most quadratic.
By~\eqref{eq:triple}, the coefficient of $z_i z_j z_k$ in $\theta(y(z))$ is the parity of
$|(i+P)\cap(j+P)\cap(k+P)|$.
The sum of elementary symmetric polynomials counts those same incidences.
When $\eta=1$ the substitution into $\psi_\lambda$ may also produce lower-degree terms, which the
projection $[\,\cdot\,]_3$ discards.

For $d\ne0$ the coefficient of $z_i z_{i+d}$ in $Q$ is
$1+\ind{M}(1+d)+\ind{M}(1-d)$ by Lemma~\ref{lem:paley}.
At $d=\pm1$ it vanishes because $2\in R$.
Otherwise it is one precisely when $\chi(1+d)=\chi(1-d)$, or equivalently $\chi(d^2-1)=-1$.
The sum of $\chi(d^2-1)$ over $\F_q$ is $-1$ by the same substitution as in Lemma~\ref{lem:paley}.
Thus $(q-1)/2$ arguments give $-1$.
Removing $d=0$ and pairing the rest under negation gives the stated size.
\end{proof}

\begin{table}[htbp]
\centering
\begin{tabular}{@{}rrrrl lrr@{}}
\toprule
$q$ & $n$ & $q+1$ & $4n$ & $E_q$ & $\Theta$ & $\Gamma(h)$ & $\Gamma(F)$\\
\midrule
7 & 4 & 8 & 16 & $\{2\}$ & $\theta$ & 16 & 30\\
23 & 12 & 24 & 48 & $\{4,8,9,10,11\}$ & $\theta$ & 48 & 94\\
31 & 16 & 32 & 64 & $\{2,4,5,7,10,11,13\}$ & $\theta+\psi_3$ & 64 & 126\\
\bottomrule
\end{tabular}
\caption{Parameters of the first three quadratic-residue examples.
The seed uses $q+1$ variables and the interleaving uses $4n$.}
\label{tab:qr}
\end{table}

At $q=7$, $P=\{0,1,2,4\}$, so the full seed is
\[
 h(a,z)=\sum_{t\in\F_7} e_3(z_t,z_{t-1},z_{t-2},z_{t-4})
                   +a\sum_{i\in\F_7}z_i z_{i+2}.
\]
The substitution $a\mapsto x_8$, $z_i\mapsto x_{1+(5i\bmod 7)}$ identifies this seed with
the $35$-term polynomial $f_{35}$ of Charnes, R\"otteler, and Beth~\cite[Sec.~5.2, p.~148]{CharnesRoettelerBeth}.
Their calculation $r_3(f_{35})=7$~\cite[p.~151]{CharnesRoettelerBeth} gives $\Gamma(h)=16$ by
Lemma~\ref{lem:rank}.

The code $\Y$ is the $[7,3,4]$ simplex code, and its dual is the $[7,4,3]$ Hamming code.
At $q=23$, $\Y$ is the $[23,11,8]$ even subcode of the $[23,12,7]$ binary Golay code.
Extending the respective duals by a parity coordinate yields the $[8,4,4]$ extended Hamming code and
the $[24,12,8]$ extended Golay code~\cite[Ch.~16]{MacWilliamsSloane1977}.
For every prime $q\equiv7\pmod8$, $\Y^\perp=\Y\oplus\gen{\one}$ by dimensions and
self-orthogonality.
Its parity extension is doubly even and self-dual, since $\Y$ is doubly even and $q+1$ is divisible
by four.

The first prime requiring the correction is $31$. Here $3\in N$, $2\in R$, and
$P\cap(P-1)\cap(P-3)=\{1,4,7\}$, so $3\in\Lambda_{31}$.
In the notation of Table~\ref{tab:qr}, the seed is
\[
 h(a,z)=\pair{x(z)}{y(z)}+\theta(y(z))+\psi_3(y(z))
              +a\sum_{d\in E_{31}}\sum_{i\in\F_{31}}z_i z_{i+d}.
\]
Its interleaving has $64$ variables, corresponding to $n=16$.

\section{Duadic codes and zero-sum triples}\label{sec:duadic}
For a prime $q\equiv1\pmod8$, negation preserves each quadratic-residue class.
This prevents the two classes from furnishing the opposite Fourier supports needed
for~\eqref{eq:split}.
Binary duadic codes allow a different choice of supports~\cite{PlessDuadic,DingPless,PlessWeights}.
We describe the splitting and the interpolation condition separately, since each imposes its own
arithmetic requirements.

\subsection{A splitting by negation}
For any odd $q>1$, let $K$ be a splitting field of $X^q-1$ over $\B$ and choose a primitive $q$th
root $\omega\in K$.
On $I_q=\Zq$ use the Fourier transform
\begin{equation}\label{eq:fourier}
 \widehat u(r)=\sum_{j\in I_q}u_j\omega^{rj},\qquad
 u_j=\sum_{r\in I_q}\widehat u(r)\omega^{-rj}.
\end{equation}
The usual normalizing factor is one in characteristic two. We have
$\widehat{\rho u}(r)=\omega^r\widehat u(r)$,
$\widehat u(2r)=\widehat u(r)^2$ for binary $u$, and
$\pair{u}{v}=\sum_r\widehat u(r)\widehat v(-r)$.

Select $S\subset I_q\setminus\{0\}$ with
\begin{equation}\label{eq:skew}
 2S=S,\qquad S\disj(-S)=I_q\setminus\{0\}.
\end{equation}
Let $\Y$ and $\X$ consist of the binary words with Fourier support contained in $S$ and $-S$,
respectively.
These are the even-like duadic codes for the splitting by $-1$.
Identifying $u$ with $\sum_j u_jX^j$ modulo $X^q-1$, their generator polynomials are
\begin{equation}\label{eq:generators}
 g_Y(X)=(X-1)\prod_{r\in-S}(X-\omega^r),\qquad
 g_X(X)=(X-1)\prod_{r\in S}(X-\omega^r).
\end{equation}

\begin{proposition}\label{prop:duadic}
The codes just defined satisfy~\eqref{eq:split}.
For odd $q>1$, a set satisfying~\eqref{eq:skew} exists if and only if $\ord_q(2)$ is odd.
\end{proposition}
\begin{proof}
Doubling preserves the root sets, so both polynomials have binary coefficients.
Their degrees are $(q+1)/2$, giving dimensions $(q-1)/2$.
The supports exclude zero, so the words have even weight.
Disjoint supports give trivial intersection, and the Fourier pairing gives self-orthogonality.
Coordinate reversal interchanges the codes.

Write $C_r=\{2^jr\bmod q:j\ge0\}$.
If $\ord_q(2)$ is odd, no $C_r$ for $r\ne0$ contains $-r$.
Otherwise some power of the doubling permutation would interchange $r$ and $-r$, contradicting its
odd order.
Choosing one orbit from each pair $C_r,C_{-r}$ gives $S$.

Conversely, if the order is even then $\ord_p(2)$ is even for some prime $p\mid q$.
Indeed, the order modulo $q$ is the least common multiple of the orders at its prime-power factors,
and the ratio $\ord_{p^k}(2)/\ord_p(2)$ is a power of the odd prime $p$.
In $\F_p^\times$ the subgroup generated by $2$ then contains $-1$.
Taking $r=q/p$ gives $C_r=C_{-r}$ modulo $q$, precluding~\eqref{eq:skew}.
\end{proof}

\subsection{Interpolation by a family of triples}
\begin{definition}
An \emph{odd zero-sum triple cover} of $S$ is a collection $\T$ of three-element subsets of $S$ such
that each $\{r,s,t\}\in\T$ satisfies $r+s+t=0$ in $I_q$, doubling permutes $\T$, and each element of
$S$ belongs to an odd number of triples.
\end{definition}
The triples may overlap. This flexibility will be useful at lengths $89$ and $233$.

\begin{theorem}[Duadic seeds]\label{thm:duadic}
Suppose $S$ satisfies~\eqref{eq:skew} and admits an odd zero-sum triple cover $\T$. Define
\begin{equation}\label{eq:spectral}
 \Theta_{\T}(y)=\sum_{\{r,s,t\}\in\T}
                  \widehat y(r)\widehat y(s)\widehat y(t).
\end{equation}
Then $\Theta_{\T}$ satisfies the hypotheses of Theorem~\ref{thm:criterion}.
The sign in~\eqref{eq:seed} is determined by
\begin{equation}\label{eq:sign}
 \sum_{r\in S}\omega^{\varepsilon r}=1+\delta,\qquad
 \delta=\frac{q-1}{2}\bmod2.
\end{equation}
\end{theorem}
\begin{proof}
Each product in~\eqref{eq:spectral} lies in $K$.
Squaring the sum doubles every frequency and permutes the triples, so the sum is fixed by Frobenius
and belongs to $\B$.
Each factor is linear over $\B$, giving degree at most three.
A cyclic shift multiplies a product by $\omega^{r+s+t}=1$.

For $r\in S$ the projected word $y_i$ has $\widehat y_i(r)=\omega^{ri}$, by projecting $\one+e_i$
onto the frequencies $S$.
The corresponding formula for $x_i$ holds on $-S$.
Hence $\pair{x_i}{\rho^\varepsilon y_i}=\sum_{r\in S}\omega^{\varepsilon r}$,
proving~\eqref{eq:sign} by Lemma~\ref{lem:frame}.

Every triple contributes one at $y_i$. Counting incidences gives
$3|\T|\equiv |S|\pmod2$, so $\Theta_{\T}(y_i)=\delta$.
For $i\ne j$ put $d=j-i$.
The contribution at $y_i+y_j$ is $(1+A)(1+B)(1+C)$, where
$A=\omega^{rd}$, $B=\omega^{sd}$, $C=\omega^{td}$. Since $ABC=1$,
\[
 (1+A)(1+B)(1+C)=A+A^{-1}+B+B^{-1}+C+C^{-1}.
\]
Each frequency occurs an odd number of times. Therefore
\[
 \Theta_{\T}(y_i+y_j)
 =\sum_{r\in S}(\omega^{rd}+\omega^{-rd})
 =\sum_{r\in I_q\setminus\{0\}}\omega^{rd}=1.
\]
Here the sum over all $I_q$ vanishes for every nonzero $d$, even when $q$ is composite.
The value at zero is immediate, completing~\eqref{eq:interpolation}.
\end{proof}

\subsection{Prime powers}
When a power of two acts with order three, its orbits supply a cover without overlaps.
The following construction uses the same multiplier on every layer of a prime power.

\begin{theorem}\label{thm:orderthree}
Let $p$ be an odd prime with $d=\ord_p(2)$ odd and divisible by three.
Then every $q=p^e$, $e\ge1$, admits a splitting~\eqref{eq:skew} and a partition into zero-sum
triples stable under doubling.
\end{theorem}
\begin{proof}
Write $d_e=\ord_{p^e}(2)$.
Since $d_e/d$ is a power of $p$, the order $d_e$ is odd.
Choose $S$ by Proposition~\ref{prop:duadic}.
The multiplier $\alpha=2^{d_e/3}$ has order three modulo $p^e$ and preserves $S$.
Moreover $p\ne3$ because $\ord_3(2)=2$.
Thus $d$ does not divide $d_e/3$, and $\alpha-1$ is a unit modulo $p^e$.
Factoring $\alpha^3-1$ gives $1+\alpha+\alpha^2=0$ modulo $p^e$.
No nonzero element is fixed by $\alpha$, so the orbits $\{r,\alpha r,\alpha^2r\}$ partition $S$ into
triples of sum zero.
Doubling commutes with $\alpha$.
\end{proof}

For $p=7,73,337,937$ the respective orders are $3,9,21,117$.
In particular $7^{2e},73^e,337^e,937^e$ are all congruent to $1$ modulo $8$, giving
$n\equiv1\pmod4$.
Table~\ref{tab:duadic} gives two concrete partitions and two covers for which the order-three
argument does not apply.

\begin{table}[htbp]
\centering
\begin{tabular}{@{}rrrl l r@{}}
\toprule
$q$ & $n$ & $\ord_q(2)$ & $J$ & Triple representatives & $\Gamma(h)$\\
\midrule
49 & 25 & 21 & $\{1,7\}$ & $(1,18,30),\ (7,14,28)$ &100\\
73 & 37 & 9 & $\{1,3,5,11\}$ & $(j,8j,64j)$ for $j\in J$ &148\\
89 & 45 & 11 & $\{1,3,5,13\}$ & $(1,8,80),\ (1,28,60)$ &180\\
233 & 117 & 29 & $\{1,3,7,17\}$ & $(1,4,228),\ (1,17,215)$ &468\\
\bottomrule
\end{tabular}
\caption{Examples of duadic splittings and covers.
The column headed $J$ specifies $S=\bigcup_{j\in J}C_j$.
Each displayed triple stands for its entire orbit under doubling, with repetitions removed.}
\label{tab:duadic}
\end{table}

For $q=49$, the multiplier $30=2^7\bmod49$ has square $18$.
The two orbits of triples in the table have sizes seven and one.
For $q=73$, $1+8+64=73$ and the four orbits each have size three.
The \hyperref[app:codes]{appendix} records the generator polynomials and distances in these two examples.

For $q=89$ and $233$, the four indicated doubling orbits are disjoint and contain no opposite pair,
as one checks by repeated doubling modulo $q$.
Their union has size $(q-1)/2$.
The first triple meets $C_1$ twice and one other orbit once.
The second meets $C_1$ and the remaining two orbits once each.
Each triple has full orbit length, since the order of two is prime greater than three and doubling
cannot fix a three-element set.
It follows that each member of $C_1$ has incidence degree three and each other element of $S$ has
degree one.

\begin{lemma}[Lifting a cover]\label{lem:liftcover}
If an odd prime $p$ admits a splitting and an odd zero-sum triple cover, so does $p^e$ for every $e\ge1$.
\end{lemma}
\begin{proof}
Let $S$ and $\T$ be the data modulo $p$.
For $1\le k\le e$, take all lifts of $S$ to units modulo $p^k$.
For each triple of $\T$ take all its lifts whose sum is zero modulo $p^k$.
Fix a lifted point and an incident triple modulo $p$.
There are $p^{k-1}$ choices for a lift of a second point, and the zero-sum equation determines the
third.
The original three residues are distinct, so this counts each incident lifted triple once.
Every incidence degree remains odd, and doubling preserves the lifted family.

Multiplication by $p^{e-k}$ embeds this layer into $\mathbb Z/p^e\mathbb Z$ as elements of valuation
$e-k$.
Distinct layers are disjoint.
In each layer the selected elements and their negatives exhaust the layer, and the triples still sum
to zero.
Taking the union over $k$ proves the assertion.
\end{proof}

Applying Lemma~\ref{lem:liftcover} to the last two rows of Table~\ref{tab:duadic} proves the claims
for $89^e$ and $233^e$.
Theorems~\ref{thm:qr}, \ref{thm:duadic}, and~\ref{thm:orderthree}, together with
Proposition~\ref{prop:lift}, now give the first two parts of Theorem~\ref{thm:main}.
The rank statements follow from Theorem~\ref{thm:criterion} and~\eqref{eq:rank}.

\section{Explicit functions and finite searches}\label{sec:finite}
To search beyond the code constructions, we use the monomial orbits of the prescribed group,
as in~\cite[Secs.~5--6]{CharnesRoettelerBeth}. This method also applies when no seed exists.

For a permutation group $G$ on the coordinates and a triple $T$, let
\[
 \Orb_G(T)=\sum_{T'\in G\cdot T}\prod_{i\in T'}x_i
\]
count each distinct monomial once.
These orbit sums form a basis of the $G$-invariant cubic space.
In particular, for the cycle $\tau_q=(u_1\ \cdots\ u_q)$ fixing $u_0$, put
$[ijk]_q=\Orb_{\gen{\tau_q}}(\{i,j,k\})$ in the variables $u_0,\ldots,u_q$.
We use commas for indices with more than one digit.
In this section the subscript of $h_m$ or $F_m$ is the \emph{number of variables}.

\subsection{Three short descriptions of seeds}\label{sec:small}
Consider the functions
\begin{align*}
 h_8 &=[123]_7+[124]_7+[125]_7+[014]_7,\\
 h_{10}&=[123]_9+[125]_9+[126]_9+[014]_9+[147]_9,\\
 h_{16}&=[123]_{15}+[127]_{15}+[128]_{15}+[1,2,13]_{15}\\
       &\quad+[138]_{15}+[012]_{15}+[014]_{15}+[015]_{15}.
\end{align*}
For the interleavings in Table~\ref{tab:finite}, set $u_0=a$ in the first copy and $u_0=b$ in the second.
For $h_{10}$, the orbit $[147]_9$ has length three, so the term count is $4\cdot9+3=39$.

\begin{table}[htbp]
\centering
\begin{tabular}{@{}r l rrrr l rr@{}}
\toprule
& \multicolumn{5}{c}{Seed} & \multicolumn{3}{c}{Interleaving}\\
\cmidrule(lr){2-6}\cmidrule(l){7-9}
$n$ & $h$ & Terms & $|W_h|$ & $d$ & $\Gamma(h)$ & $F$ & Terms & $\Gamma(F)$\\
\midrule
4 & $h_8$ & 28 & 16 & 1 & 16 & $F_{16}$ & 56 & 30\\
5 & $h_{10}$ & 39 & 32 & 0 & 22 & $F_{20}$ & 78 & 42\\
8 & $h_{16}$ & 120 & 256 & 1 & 32 & $F_{32}$ & 240 & 62\\
\bottomrule
\end{tabular}
\caption{Cyclic seeds and their interleavings.
Each seed has constant Walsh magnitude as shown.
The column $d$ gives $\dim\rad T_h$.
Term counts refer to the specified coordinates.}
\label{tab:finite}
\end{table}

To compute $W_{h_m}$, initialize $A(x)=(-1)^{h_m(x)}$. For each $i$ replace the pairs
$(A(x),A(x+e_i))$ with $x_i=0$ by their sum and difference, in that order.
After $m$ passes, $A=W_{h_m}$. In each case $A(0)>0$ and $|A|$ is constant.
In particular $\wt(h_{16})=(2^{16}-256)/2=32640$. Row reduction of $B_3(h_m)$ gives $d$.

\subsubsection{The published seeds}
Charnes, R\"otteler, and Beth give $h_8$ and $h_{10}$ explicitly~\cite[Secs.~5.2 and~6,
p.~149]{CharnesRoettelerBeth}. Set $u_0=x_m$ and $u_i=x_i$ for $1\le i<m$.
Comparing orbits gives $f_{28}=h_8$ and $f_{35}=h_8+[135]_7$, where the subscripts on $f$
count terms. The latter is the Paley seed of Section~\ref{sec:qr} after relabeling.
Their $C_9$-invariant example is $h_{10}$, with the digit $0$ denoting $x_{10}$.
Interleaving two copies gives the $(2)(18)$ symmetry for $n=5$.
The $14$-dimensional space of $\tau_9$-invariant cubics contains $72$ bent functions, as in
\href{https://web.archive.org/web/20060717215537/http://www.iqc.ca/~mroetteler/BENT/S10_1.html}{\texttt{S10\_1}}~\cite{Catalogue}.
Their affine hull has dimension ten.

\subsubsection{The completed Maiorana--McFarland class}
The $39$-term seed $h_{10}$ is linearly equivalent to $P=h_4^{10}$, the $72$-term representative
of Polujan and Pott~\cite[Table~4]{PolujanPott}.
In lexicographic order of triples the coefficients of $P$ are the $120$ bits of the base-$32$
numeral $\mathtt{3nbrkdcktp5euatcfbbrevhk}$, most significant bit first.
Encoding $v$ by $\sum_{i=1}^{10}2^{i-1}v_i$, take the columns of $L$ in order $u_0,\ldots,u_9$ to be
\[
 (1023,625,677,908,842,626,565,653,906,850).
\]
Binary elimination gives $\rank L=10$, and evaluating at the $1024$ inputs gives $h_{10}(u)=P(Lu)$.

For constructions outside $\MM$, see~\cite{PolujanPott,SpecialClasses}.
We can check $F_{20}\notin\MM$ directly. The \emph{relaxed linearity index} of $f$ is the
largest dimension of a subspace $V$ such that $D_uD_v f$ is constant for all $u,v\in V$.
For $h=h_{10}$ set $B_u=(T_h(u,e_i,e_j))_{0\le i,j<10}$. Each triple $\{i,j,k\}$
adds $u_k$ to entries $ij,ji$ and likewise under cyclic permutation of the indices.
Row reduction for the $2^{10}$ choices of $u$ gives ranks $0,4,6,8$ with respective
multiplicities $1,9,222,792$.

For a cubic, constancy of $D_uD_v h$ is equivalent to $B_uv=0$. Thus $V\subseteq\ker B_u$
for every $u\in V$. A five-dimensional $V$ would supply $31$ nonzero directions of rank at
most five, but only nine exist. The bound four is attained by
$\gen{e_0,\,e_i+e_{i+3}+e_{i+6}\ (1\le i\le3)}$, as substitution on the six basis pairs verifies.
For $F_{20}=h\oplus h$, both projections of any such $V$ satisfy the same condition for $h$,
since a sum of functions on disjoint blocks is constant only if each is constant. The index
is at most eight, with equality by taking two copies of the displayed subspace.
Every member of $\MM$ on $20$ variables is affine on all cosets of a fixed ten-dimensional
subspace, obtained from the first block by the affine change of variables. Its index is at least
ten. This proves the exclusion. Also, $\rad T_{F_{20}}=0$, so every first derivative in a
nonzero direction is quadratic.

\subsubsection{What the sixteen-variable example distinguishes}
The $168$-term polynomial in
\href{https://web.archive.org/web/20060717215410/http://www.iqc.ca/~mroetteler/BENT/S16_14.html}{\texttt{S16\_14}}
of the catalogue has radical dimension two, by the same matrix computation.
Thus it is EA-inequivalent to $h_{16}$, whose radical is generated by the all-one vector.
The latter also cannot be EA-equivalent to a direct sum of homogeneous cubic bent functions on
smaller nonempty blocks.
The only possible dimension splits are $6+10$ and $8+8$.
The six-variable class has radical dimension three and the two eight-variable classes have
dimensions one and two~\cite[Table~4 and its note]{PolujanPott}.
Either split therefore gives dimension at least two.

Carlet et al.~\cite[Table~2 of the preprint]{Counts} list $168$ terms at dimension sixteen.
The seed $h_{16}$ realizes $120$. Term counts alone cannot distinguish EA classes, as the two
expressions for $h_{10}$ show. The primary construction of Seberry, Xia, and Pieprzyk has rank
$m+2$~\cite[Corollary~3.4]{PolujanPott}. The next example exhibits another rank within $\MM$.

\subsection{A direct construction in twenty-four variables}\label{sec:24}
First consider the full space fixed by~\eqref{eq:crb}.
Write $L=4n-2$ and let $\rho$ now shift the $L$ coordinates of $z$.
Grouping the monomials by their intersection with $\{a,b\}$ shows that every invariant cubic has a
unique expression
\begin{equation}\label{eq:normal}
 R(z)+aQ(z)+bQ^\rho(z)+c\,ab\sum_{i=0}^{L-1}z_i,
 \qquad R^\rho=R,\quad Q^{\rho^2}=Q,\quad c\in\B,
\end{equation}
where $R$ and $Q$ have only cubic and quadratic terms, respectively, and the superscript permutes
variables.
Indeed, $\sigma_n$ exchanges the two single-coordinate parts and shifts their $z$ indices by one.

The number of shift orbits on triples of $z$ coordinates is
\[
 p(L)=\frac{(L-1)(L-2)+4\cdot\ind{3\mid L}}{6}.
\]
In Burnside's count, the identity fixes $\binom L3$ triples.
The only other possible contributions are the two shifts of order three, each fixing $L/3$ triples
when $3\mid L$.
Each pair of indices has full orbit under $\rho^2$ since this permutation has odd order $L/2$ and
acts freely on the indices.
Thus $Q$ contributes $L-1$ parameters.
The total dimension is $L+p(L)$, equal to $64$ for $n=5$ and $92$ for $n=6$.

At $n=6$ a seed would have $12$ variables.
The $11$-cycle gives $15$ cubic orbits on its moving coordinates and five quadratic orbits to
multiply by the fixed coordinate.
Testing the $2^{20}$ choices by the method below yields no bent function.
Instead, set
\[
 (x_1,x_2,x_3,\ldots,x_{24})=(a,b,z_0,\ldots,z_{21})
\]
and impose the extra permutation $\mu(z_i)=z_{3i\bmod22}$ fixing $a,b$.
Since $\ord_{22}(3)=5$ and $\mu\sigma_6\mu^{-1}=\sigma_6^3$,
$G=\gen{\sigma_6,\mu}\cong C_{22}\rtimes C_5$. Its action on triples has only $20$ orbits.

\begin{table}[htbp]
\centering
\begin{tabular}{@{}rl@{\qquad}rl@{\qquad}rl@{\qquad}rl@{}}
\toprule
$j$ & Triple & $j$ & Triple & $j$ & Triple & $j$ & Triple\\
\midrule
1 & $(1,2,3)$ & 6 & $(1,4,6)$ & 11 & $(3,4,9)$ & 16 & $(3,4,17)$\\
2 & $(1,3,4)$ & 7 & $(3,4,5)$ & 12 & $(3,4,11)$ & 17 & $(3,4,19)$\\
3 & $(1,3,5)$ & 8 & $(3,4,6)$ & 13 & $(3,4,13)$ & 18 & $(3,5,7)$\\
4 & $(1,3,10)$ & 9 & $(3,4,7)$ & 14 & $(3,4,14)$ & 19 & $(3,5,9)$\\
5 & $(1,3,14)$ & 10 & $(3,4,8)$ & 15 & $(3,4,15)$ & 20 & $(3,5,13)$\\
\bottomrule
\end{tabular}
\caption{The $G$-orbits on coordinate triples in dimension $24$, indexed by their lexicographically
least members.
Orbits $1$ and $5$ have size $22$.
All others have size $110$.}
\label{tab:orbits}
\end{table}

Let $O(J)$ sum the orbit polynomials indexed by $J$ in Table~\ref{tab:orbits}.
The following solution has $22+5\cdot110=572$ terms.
\begin{equation}\label{eq:f24}
 f_*=O(2,3,5,7,11,14).
\end{equation}
Orbit seven contains every consecutive triple on the long cycle. Orbit two joins $a,b$ to that cycle.
Thus the monomial hypergraph is connected, ruling out a direct sum on the displayed coordinates.
A linear change of variables need not preserve connectedness.

\begin{proposition}\label{prop:24}
The $G$-invariant homogeneous cubic bent functions form the affine space
$f_*+\Span\{v_1,\ldots,v_7\}$, where
\begin{align*}
 v_1&=O(11,13),             & v_2&=O(7,18),\\
 v_3&=O(2,3,4,6),           & v_4&=O(2,4,14,15),\\
 v_5&=O(10,12,17,19),       & v_6&=O(8,9,16,20),\\
 v_7&=O(7,8,10,11,12,16).  &&
\end{align*}
The space has $128$ members. Each belongs to $\MM$ and has $\Gamma$-rank $46$.
\end{proposition}

\begin{proof}[Proof by finite enumeration]
For a basis of $D$ orbit polynomials, let $B(x)\in\B^D$ be their values at $x$.
For each frequency $t$ form the integer array
\[
 A_t(y)=\sum_{x:B(x)=y}(-1)^{t\cdot x}.
\]
A Walsh transform over $\B^D$ tests all coefficient vectors $c$ simultaneously, since
\begin{equation}\label{eq:hist}
 \sum_y A_t(y)(-1)^{c\cdot y}=W_{c\cdot B}(t).
\end{equation}
To compute $B$, initialize its array at the support of each monomial in orbit $j$ with the $j$th
unit vector, and set other entries to zero.
For each input coordinate $i$, add the entry at $x$ to the one at $x+e_i$ whenever $x_i=0$.
This binary subset sum evaluates every orbit polynomial.

For $D=20$ retain $c$ only when the absolute value in~\eqref{eq:hist} is $4096$ at every tested
frequency.
Using successively all frequencies supported on the first $j$ coordinates gives
\[
\begin{array}{c|rrrrrrr}
 j&0&1&2&3&4&5&6\\ \hline
 \text{remaining}&47045&11964&11316&854&336&192&128.
\end{array}
\]
The $128$ remaining coefficient vectors are exactly the sums of the vector for $f_*$ and all binary
combinations of the seven displayed vectors, as checked by direct comparison.
The same procedure for $10$ and $12$ variables leaves $72$ and two candidates, respectively, at
$j=6$.
Full Walsh transforms confirm all $72$ in dimension ten and exclude both in dimension twelve.

To certify the remaining $24$-variable functions without testing further frequencies, use the
complementary subspaces
\[
 U_0=\gen{e_1+e_2,\ e_{3+i}+e_{14+i}\ (0\le i<11)},\qquad
 V_0=\gen{e_1,e_3,\ldots,e_{13}}.
\]
For every remaining function $f$ and each pair $u,v$ of distinct displayed basis vectors of $U_0$,
$D_uD_v f$ vanishes at zero and the $24$ unit vectors.
These derivatives are affine, hence vanish everywhere.
Thus $f$ is affine on each coset of $U_0$.
Write $u_1,\ldots,u_{12}$ for this basis.
Evaluating
\[
 y\longmapsto \bigl(D_{u_i}f(y)\bigr)_{i=1}^{12}\qquad(y\in V_0)
\]
gives $4096$ distinct values for each $f$.
In these coordinates $f$ therefore has the Maiorana--McFarland form with a permutation of the
slopes.
Finally the matrix of Lemma~\ref{lem:rank} has rank $22$ in every case, giving $\Gamma(f)=46$.
\end{proof}

\subsection{The thirty-two representatives}
Swapping $x_1,x_2$ and independently reflecting $z_i\mapsto z_{-i}$ give two commuting involutions
normalizing $G$.
Their group $K_0$ has order four.
A compact transversal for its action on the solutions in Proposition~\ref{prop:24} is obtained by
setting
\begin{align*}
 H&=\Span\{v_1,v_2,v_7\},\qquad w_1=v_5,\\
 w_2&=O(2,4,10,12,14,15,17,19),\\
 w_3&=O(7,9,11,17,19,20).
\end{align*}
In fact, the collection
\begin{equation}\label{eq:transversal}
 \mathcal F=\bigsqcup_{w\in\{0,w_1,w_2,w_3\}}(f_*+w+H)
\end{equation}
has $32$ members.
Applying the four permutations to their orbit indices yields $128$ distinct coefficient vectors,
exhausting the affine space.
The six vectors $v_1,v_2,v_7,w_1,w_2,w_3$ are independent, so $\mathcal F$ has affine hull of
dimension six.
The four offsets can equivalently be written as
\[
 p w_1+r w_2+pr(w_1+w_2+w_3),\qquad p,r\in\B.
\]
Thus the quadratic five-parameter description concerns the chosen representatives.
The full family is affine.
Table~\ref{tab:counts} gives both distributions.
This count concerns only $K_0$.
Classification under arbitrary coordinate permutations or EA equivalence requires further
invariants.

\begin{table}[htbp]
\centering
\begin{tabular}{@{}lrrrrr@{}}
\toprule
ANF terms & 572 & 792 & 1012 & 1232 & 1452\\
\midrule
$\gen{\sigma_6}$-orbits & 26 & 36 & 46 & 56 & 66\\
Representatives in $\mathcal F$ & 4 & 4 & 16 & 4 & 4\\
All $G$-invariant solutions & 16 & 16 & 64 & 16 & 16\\
\bottomrule
\end{tabular}
\caption{Term counts in the $24$-variable family.
Each $\gen{\sigma_6}$-orbit on monomials has length $22$.}
\label{tab:counts}
\end{table}

\subsection{Restrictions excluded at \texorpdfstring{$n=7$}{n=7}}\label{sec:seven}
Interleaving at $n=7$ would require a seed $h(a,z)=R(z)+aQ(z)$ with a $13$-cycle.
There are $22$ orbits for $R$ and six for $Q$.
For $h$ to be bent, the identity
\[
 W_h(b,u)=W_R(u)+(-1)^bW_{R+Q}(u)
\]
forces exactly one of $W_R(u),W_{R+Q}(u)$ to vanish and the other to have magnitude $128$ at each
$u$.
Among all $2^{22}$ choices for $R$, exactly $384$ have Walsh values in $\{0,\pm128\}$.
Combining these with the $64$ choices for $Q$ yields no pair with the required complementary
supports.
This excludes every seed of length $13$.

We also test four subspaces of the $28$-variable space~\eqref{eq:normal}.
Impose $z_i\mapsto z_{ki\bmod26}$ for $k=7,17$, with $a,b$ either fixed or exchanged.
Their respective dimensions are $15,15,28,28$.
We use two necessary conditions for bentness.

For $k=17$ the restriction $R(z)=f(0,0,z)$ has $20$ orbit coefficients, with eight further
coefficients for terms involving $a,b$.
Averaging the four Walsh coefficients of $f$ over the two exceptional frequencies gives $W_R(u)$.
A necessary condition is therefore
$W_R(u)\in\{0,\pm8192,\pm16384\}$.
Encode $u$ by $\sum_{i=0}^{25}2^i u_i$. Testing~\eqref{eq:hist} at masks
$0,1,3,5,17,33,8193,15,27$ leaves $57$ choices for $R$, hence $57\cdot 2^8=14592$ candidates for
each action on $a,b$.

For every nonzero direction $v$, the derivative $D_vf$ of a bent function is balanced, by Walsh
inversion applied to $W_f^2$.
For $g$ of degree at most two, this amounts to testing whether $g(v)\ne g(0)$ for some basis vector
of the radical of
$g(x+y)+g(x)+g(y)+g(0)$.
Indeed, squaring $\sum_x(-1)^{g(x)}$ and summing first over $x$ at fixed difference $v$ gives $2^m$
times the sum of $(-1)^{g(v)+g(0)}$ over that radical.
The exponent is linear there.
This yields a short test by binary elimination.

\begin{table}[htbp]
\centering
\begin{tabular}{@{}r l r r r r r r r@{}}
\toprule
$k$ & $a,b$ & Start & $e_a$ & $e_a+e_b$ & $e_0$ & $e_0+e_1$ & $e_0+e_2$ & $e_0+e_4$\\
\midrule
7 & Fixed & 32768 & 8192 & 0 & -- & -- & -- & --\\
7 & Exchanged & 32768 & 12288 & 0 & -- & -- & -- & --\\
17 & Fixed & 14592 & 6384 & 1824 & 1416 & 264 & 2 & 0\\
17 & Exchanged & 14592 & 5472 & 0 & -- & -- & -- & --\\
\bottomrule
\end{tabular}
\caption{Necessary derivative tests at $n=7$.
Entries give the remaining candidates after each direction.
A dash indicates that no test was needed.
Only the multiplier-$17$ rows use the preliminary Walsh test.}
\label{tab:seven}
\end{table}

In Table~\ref{tab:seven}, $e_i$ denotes the direction of $z_i$.
These counts exclude the four specified multiplier groups. Together with the two explicit
seeds $h_{10},h_{16}$ and the failed length-$11$ seed search, the length-$13$ calculation
completes the proof of Theorem~\ref{thm:main}.
The restrictions on the multipliers are essential, as the following construction shows.

\section{A construction in every admissible dimension}\label{sec:all}
The $24$-variable search suggests a construction that works without a seed.
Set $q=2n-1\ge3$. The half-turn $\sigma_n^q$ exchanges $a$ with $b$ and $z_i$ with $z_{i+q}$.
Its fixed space $U_0$ consists of vectors constant on each of these $q+1$ pairs.
As in Proposition~\ref{prop:24}, we seek a function that is affine on every coset of $U_0$,
with a different linear part on each coset. We choose the linear parts first and then
verify that the resulting polynomial is homogeneous in the original variables.

\subsection{Coordinates for the half-turn}
For $i\in\Zq$, let $E_i$ and $O_i$ denote the two variables $z_j$ with $j\equiv i\pmod q$,
using the even index for $E_i$ and the odd index for $O_i$. Since $q$ is odd,
\[
 w_i=E_i+O_i=z_i+z_{i+q},\qquad
 \sigma_n\colon a\leftrightarrow b,\quad E_i\mapsto O_{i+1},\quad O_i\mapsto E_{i+1}.
\]
Two inputs have the same pair sums $\tau=a+b$ and $w=(w_i)_i$ exactly when their difference
lies in $U_0$.
Write $\ell(x)=\sum_i x_i$, let $\one$ be the all-one vector and set $U=\ker\ell\subset\B^q$.
Separate each row into its parity and its even-weight part by setting
\begin{equation}\label{eq:paired}
 \begin{aligned}
 c&=\ell(w), &u&=w+c\one, &t&=\tau+c,\\
 d&=\ell(O), &v&=O+d\one, &h&=a+d.
 \end{aligned}
\end{equation}
The inverse gives $w=u+c\one$, $O=v+d\one$, $E=w+O$, $a=h+d$ and $b=a+t+c$.
Thus $x=(h,d,v)$ and $y=(c,t,u)$ range independently over $V=\B^2\times U$.
Fixing $y$ specifies a coset, and $x$ gives coordinates within it.

Choose a set $C\subseteq(\Zq)\setminus\{0\}$ of odd cardinality with $C\cap(-C)=\varnothing$.
It defines a directed graph with arcs $i\to i+j$ for $j\in C$. For this \emph{connection set} put
\[
 (Ap)_i=\sum_{j\in C}p_{i+j},\qquad
 \beta(p)=\pair{p}{Ap}\quad(p\in\B^q),\qquad L_t=A+(1+t)A^\top .
\]
Both $A$ and $A^\top$ fix $\one$ and preserve $U$, since every row and column has odd weight.
We use $t$ to select one of two linear maps on $U$ and define
\begin{equation}\label{eq:all}
 H_{q,C}=h\bigl(c+\beta(u)\bigr)+dt+\pair{v}{L_tu}.
\end{equation}

\begin{proposition}[Cyclic criterion]\label{prop:cyclic}
The function $H_{q,C}$ is homogeneous cubic in the original coordinates and is fixed by $\sigma_n$.
It is bent if and only if both $A$ and $A+A^\top$ are invertible on $U$.
In that case adding any function of $\tau$ and $w$ preserves bentness and membership in $\MM$.
\end{proposition}
\begin{proof}
\emph{Bentness.}
Since $q$ is odd, $U^\perp=\gen{\one}$ intersects $U$ trivially, so the dot product on
$V$ is nondegenerate. An invertible linear substitution only permutes the Walsh frequencies,
by the inverse transpose. In the new coordinates~\eqref{eq:all} reads $\pair{x}{\pi(y)}$ with
\begin{equation}\label{eq:slopemap}
 \pi(c,t,u)=\bigl(c+\beta(u),\,t,\,L_tu\bigr).
\end{equation}
For $F(x,y)=\pair{x}{\pi(y)}+g(y)$, summation over $x$ gives
\[
 W_F(r,s)=\sum_{y\in V}(-1)^{g(y)+\pair{s}{y}}
              \sum_{x\in V}(-1)^{\pair{x}{\pi(y)+r}}
          =2^{q+1}\sum_{y:\,\pi(y)=r}(-1)^{g(y)+\pair{s}{y}}.
\]
The inner sum vanishes unless $\pi(y)=r$, when it equals $|V|=2^{q+1}$.
A permutation gives one summand for every $r$. Otherwise some $r$ has no preimage, so
the corresponding Walsh coefficients are zero. The second output fixes $t$. If $L_t$ is singular, the last output misses a value in $U$.
Otherwise it determines $u$ and the first output recovers $c$. Thus both $L_0=A+A^\top$ and
$L_1=A$ must be invertible on $U$, and this suffices. Since $\tau=t+c$ and $w=u+c\one$, any function of the pair sums
is a permissible $g(y)$. With $\pi$ a permutation this is the Maiorana--McFarland form,
so the original function belongs to its EA closure $\MM$.

\emph{Symmetry.}
Simultaneous translation of the rows preserves~\eqref{eq:all}. Swapping $a,b$ and the rows
fixes $y$ and sends $x$ to $(h+t,d+c,v+u)$. The change in value is
$t\beta(u)+\pair{u}{L_tu}=0$, since $\pair{u}{A^\top u}=\beta(u)$.
Composing these two operations gives $\sigma_n$.

\emph{Homogeneity.}
The identities $\beta(w)=\beta(u)+c$, $L_t\one=L_t^\top\one=t\one$ and
$dt(1+c)=\tau d(1+c)$ give
\begin{equation}\label{eq:original-pairs}
 H_{q,C}=(a+d)\beta(w)+\tau d(1+c)+\pair{O}{Aw}+(1+t)\pair{O}{A^\top w}.
\end{equation}
To see the cancellation of all lower-degree terms, write $X_D(i)=\sum_{j\in D}X_{i+j}$
for any row $X$. Let $D=(\Zq)\setminus(-C)$ and $C'=(\Zq)\setminus(C\cup\{0\})$.
In the original variables we have
\begin{equation}\label{eq:three-sums}
\begin{aligned}
 H_{q,C}&=P+Q+R,\\
 P&=\sum_i\bigl[aE_i\bigl(E_C(i)+O_D(i)\bigr)+bO_i\bigl(O_C(i)+E_D(i)\bigr)\bigr],\\
 Q&=\sum_i E_iO_i w_C(i),\\
 R&=\sum_i w_i\bigl(E_C(i)O_{C'}(i)+O_C(i)E_{C'}(i)\bigr).
\end{aligned}
\end{equation}
Indeed, $X_D(i)=\ell(X)+(A^\top X)_i$ and $X_{C'}(i)=\ell(X)+X_i+(AX)_i$.
Substituting these identities and using $E=w+O$ gives
\[
\begin{aligned}
 P&=a\beta(w)+\tau d(1+c)+\tau\pair{O}{A^\top w},\\
 Q+R&=d\beta(w)+c\pair{O}{A^\top w}+\pair{O}{(A+A^\top)w}.
\end{aligned}
\]
In the second line the products $(AE)_i(AO)_i$ cancel in pairs.
Since $w_iO_i=E_iO_i+O_i$ and $w_iE_i=E_iO_i+E_i$, the terms containing $E_iO_i$ cancel $Q$.
Adding the lines recovers~\eqref{eq:original-pairs}.
Each expanded product uses three distinct variables because $0\notin C$ and $C'$ avoids
both $0$ and $C$. The term $aE_iO_i$ occurs exactly once, since $0\in D$.
Thus the polynomial is nonzero and homogeneous cubic.
\end{proof}

\subsection{The directed cycle and the conjecture}
\begin{theorem}[Directed cycle]\label{thm:all}
For every integer $n\ge2$, put $q=2n-1$ and $H_q=H_{q,\{1\}}$.
Then $H_q$ is a $\sigma_n$-invariant homogeneous cubic bent function in $\MM$ on $4n$ variables.
Its monomial hypergraph is connected. It belongs to an affine family of such functions of dimension
\begin{equation}\label{eq:all-dimension}
 d_n=\left\lceil\frac{2n(n-1)}3\right\rceil .
\end{equation}
\end{theorem}
\begin{proof}
For $C=\{1\}$, the operator $A=S$ is the cyclic shift $(Sx)_i=x_{i+1}$ and $S^\top=S^{-1}$.
If $(S+S^{-1})x=0$, then $x_{i+2}=x_i$ for every $i$.
Since $q$ is odd, a step of two visits every residue. Thus $x$ is constant, and
the only constant vector in $U$ is zero. The shift itself permutes $U$, so both restrictions
in Proposition~\ref{prop:cyclic} are invertible. This proves Conjecture~\ref{conj:crb}, since $2q+2=4n$.

Let $\mathcal K_q$ be the span of the distinct orbit sums of squarefree cubic monomials in
$\tau,w_0,\ldots,w_{q-1}$ under cyclic translation of the $w_i$.
The linear forms have disjoint supports, so these polynomials remain homogeneous cubic in the
original variables. Restriction to $b=0$, $O=0$ shows that distinct orbit sums are independent.
Every member of $H_q+\mathcal K_q$ is invariant and bent by Proposition~\ref{prop:cyclic}.
The monomials $aE_iO_i$ and $bE_iO_i$ survive every addition, since no product of distinct forms
contains both $E_i$ and $O_i$. They connect all vertices of the monomial hypergraph.

There are $(q-1)/2$ orbits of the form $\tau w_iw_j$, one for each unordered cyclic distance.
A nonidentity translation fixing a triple of $w$-indices must cyclically permute them.
If $3\mid q$, the two translations of order three each fix the $q/3$ equally spaced triples.
All other nonidentity translations fix none. Averaging the fixed-point counts, with
$\binom q3$ triples for the identity, gives
\[
 \dim\mathcal K_q=\frac{q-1}{2}+\frac{(q-1)(q-2)+4\ind{3\mid q}}6
 =\left\lceil\frac{q^2-1}{6}\right\rceil=d_n .
\]
\end{proof}

\subsection{Equal term counts and different ranks}
For $q\ge5$ define
\[
 K(w)=\sum_{i\in\Zq}w_iw_{i+1}w_{i+2},\qquad \widetilde H_q=H_q+K(w).
\]
Adding $K$ changes only the constant term on each coset of $U_0$.
The next result shows that the slopes and the number of monomials together still do not
determine the EA class.

\begin{proposition}\label{prop:allrank}
The ANF of $H_q$ has $2q(3q-5)$ terms and $\Gamma(H_q)=4q+2$.
For $q\ge5$, $\widetilde H_q$ has the same number of terms and $\Gamma(\widetilde H_q)=4q+4$.
\end{proposition}
\begin{proof}
\emph{Counting terms.}
Write $A_{ij}=[j-i\in C]$, with brackets denoting indicators in $\B$.
Collecting the terms of~\eqref{eq:three-sums} gives
\[
 \begin{array}{c|l}
 \text{monomial} & \text{coefficient}\\ \hline
 aE_iE_j\ (i\ne j) & A_{ij}+A_{ji}\\
 aE_iO_j & 1+A_{ji}\\
 E_iO_iE_j\ (i\ne j) & A_{ij}\\
 E_iE_jO_k\ (i,j,k\text{ distinct}) & A_{ij}+A_{ji}+A_{ik}+A_{jk}.
 \end{array}
\]
The first two rows come from $P$, the third from $Q$, and the last from $R$.
In the last row the summand of $R$ indexed by $i$ contributes
$A_{ij}(1+A_{ik})+A_{ik}(1+A_{ij})=A_{ij}+A_{ik}$. The summand indexed by $j$
accounts for the other two terms. Interchanging $a,b$ and $E,O$ gives all remaining types.
In general, $P$ contributes $2q\bigl(|C|+q-|C|\bigr)=2q^2$ terms because $C$ avoids
$-C$, and $Q$ contributes $2q|C|$.

For $C=\{1\}$, the last row has $q$ adjacent pairs $\{i,i+1\}$,
each allowing all $k$ except $i,i+1,i+2$. Each of the $q(q-3)/2$ nonadjacent pairs
$\{i,j\}$ allows exactly $i+1$ and $j+1$. Including the row interchange gives $4q(q-3)$ terms
in $R$ and $2q(3q-5)$ in total. At $q=3$ the sum $R$ vanishes. The eight-variable example
therefore has the $18$ terms of $P$ and the six terms of $Q$.
When $q\ge5$ the consecutive triples have distinct supports. Of the eight terms in
$w_iw_{i+1}w_{i+2}$, exactly four occur in $H_q$. They are the mixed terms whose unique
$E$ or unique $O$ is at $i$ or $i+1$. Adding $K$ therefore preserves the count.

\emph{Ranks.}
Put $B_j(u)=\sum_i u_i u_{i+j}$. Since $\ell(u)=0$,
$K(u+c\one)=K(u)+cB_2(u)+c$. Indeed, adjacent pairs occur twice, the linear
terms sum to $c\ell(u)=0$, and the $q$ constant terms sum to $c$.
For $\lambda=0,1$ (only $\lambda=0$ at $q=3$), the degree-three part of $H_q+\lambda K$
in the coordinates~\eqref{eq:paired}, modulo terms of degree at most two, is
\[
 hB_1(u)+t\pair{v}{S^{-1}u}+\lambda\bigl(K(u)+cB_2(u)\bigr).
\]
Write a direction with components $\delta h,\delta d,\delta v,\delta c,\delta t,\delta u$.
In an affine first derivative, the quadratic terms involving $t,v$ force $\delta u=0$ by
nondegeneracy on $U$. The terms involving $v,u$ then force $\delta t=0$, and those involving
$t,u$ force $\delta v=0$. The remaining condition is
\[
 \delta h(S+S^{-1})+\lambda\,\delta c(S^2+S^{-2})=0\quad\text{on }U,
\]
by polarization of the two quadratic forms.
Both operators annihilate $\one$, so equality on $U$ implies equality on all of $\B^q$.
The first operator is nonzero. For $q\ge5$ the two matrices have nonempty, disjoint supports.
Hence $\delta h=0$ and $\lambda\,\delta c=0$, while $\delta d$ is free.
The radical dimensions are two and one, respectively. Lemma~\ref{lem:rank} in the original
homogeneous coordinates gives the two ranks and proves EA-inequivalence.
\end{proof}

\begin{table}[htbp]
\centering
\begin{tabular}{@{}rrrrrrr@{}}
\toprule
$n$ & $q$ & Variables & ANF terms & $\Gamma(H_q)$ & $\Gamma(\widetilde H_q)$ & $d_n$\\
\midrule
2 & 3 & 8 & 24 & 14 & -- & 2\\
3 & 5 & 12 & 100 & 22 & 24 & 4\\
4 & 7 & 16 & 224 & 30 & 32 & 8\\
5 & 9 & 20 & 396 & 38 & 40 & 14\\
6 & 11 & 24 & 616 & 46 & 48 & 20\\
7 & 13 & 28 & 884 & 54 & 56 & 28\\
8 & 15 & 32 & 1200 & 62 & 64 & 38\\
9 & 17 & 36 & 1564 & 70 & 72 & 48\\
10 & 19 & 40 & 1976 & 78 & 80 & 60\\
11 & 21 & 44 & 2436 & 86 & 88 & 74\\
12 & 23 & 48 & 2944 & 94 & 96 & 88\\
\bottomrule
\end{tabular}
\caption{Parameters of the directed-cycle family from Theorem~\ref{thm:all} and
Proposition~\ref{prop:allrank}. The term count applies to both functions for $n\ge3$.
The last column gives $\dim\mathcal K_q$.}
\label{tab:all}
\end{table}

\subsection{What the finite searches detect}
No monomial of $K'\in\mathcal K_q$ uses both $E_0$ and $O_0$.
Thus the coefficient of $E_0O_0E_j$ in $H_{q,C}+K'$ is $[j\in C]$ for $j\ne0$.
An odd multiplier $k$ on the $z$-indices preserves parity, so invariance
requires $kC=C$ even if it exchanges $a$ and $b$. Conversely, a multiplier fixing $a,b$ and
preserving $C$ fixes $H_{q,C}$ by~\eqref{eq:three-sums}.

To check bentness in the next two examples, write $A=\sum_{j\in C}S^j$,
$B=A+A^\top$ and $J=\sum_{j=0}^{q-1}S^j=\one\one^\top$.
Squaring $A$ doubles the exponents in characteristic two. On $U$, $J=0$.

\emph{Twenty-four variables.}
The directed cycle gives $616$ terms, a count absent from Table~\ref{tab:counts}.
The two orbits of multiplication by $3$ on nonzero residues modulo $11$ are
$\mathcal R=\{1,3,4,5,9\}$ and $-\mathcal R$. These are the only connection sets fixed by this multiplier,
since their union contains opposite pairs. For either choice $2C=-C$, so
\[
 A(I+A)=A+A^\top=B=I+J.
\]
Consequently $B$ is the identity on $U$ and $I+A$ inverts $A$ there.
Expanding~\eqref{eq:three-sums} in the basis of Table~\ref{tab:orbits} gives
\[
 H_{11,\mathcal R}=O(2,3,5,8,10,12,14,16)=f_*+v_7,\qquad H_{11,-\mathcal R}=f_*+v_7+v_4.
\]
Translation and multiplication by $3$ act on the indices of the $w_i$ and fix $\tau$.
On cubic monomials in these forms the group has four orbits, represented by
$\tau w_0w_1$, $w_0w_1w_2$, $w_0w_1w_3$ and $w_0w_1w_5$.
Indeed, applying $i\mapsto 3^s i+r$ for $0\le s<5$, $0\le r<11$ gives $55$ distinct
monomials per representative and exhausts the $\binom{12}{3}=220$ monomials.
Expanding their orbit sums gives $v_3$, $v_1+v_2$, $v_6$ and $v_5$, respectively.
Hence the intersection of the cyclic families with Proposition~\ref{prop:24} is
\[
 f_*+v_7+\Span\{v_4,v_3,v_1+v_2,v_6,v_5\}.
\]
Its $32$ members comprise all $16$ solutions of ANF weight $792$ and all $16$ of weight $1232$.
This counts individual polynomials in the displayed coordinates, independently of the choice
of representatives in~\eqref{eq:transversal}.

\emph{Twenty-eight variables.}
The space $H_{13}+\mathcal K_{13}$ contains $2^{28}$ solutions. Since $7^6=17^3=-1$ modulo
$13$, neither multiplier in Section~\ref{sec:seven} can preserve a nonempty set disjoint from
its negative. For each of the two $884$-term examples $H_{13}$ and $\widetilde H_{13}$, the
Walsh coefficients have magnitude $2^{14}$. Their sum is $2^{28}$ because the functions vanish
at zero. Thus $134\,225\,920$ coefficients are positive and $134\,209\,536$ are negative,
in agreement with the direct transforms.

A different multiplier does occur. For $C=\{1,3,9\}$ we have $3C=C$, $4C=-C$, and
$C,2C,4C,8C$ partition the nonzero residues modulo $13$. Hence
\[
 B=A+A^4=A(I+A^3),\qquad B(I+B)=I+J.
\]
Both $B$ and $A$ are therefore invertible on $U$. To count the terms of $H_{13,C}$, call
$\{i,j\}$ adjacent when $j-i\in C\cup(-C)$. There are $39$ adjacent and $39$ nonadjacent pairs.
The six ordered differences of distinct elements of $C$ are precisely the six nonzero residues
outside $C\cup(-C)$. Thus $i+C$ and $j+C$ are disjoint for adjacent pairs and meet once otherwise.

For adjacent pairs, the coefficient of $E_iE_jO_k$ with $k\ne i,j$ is one precisely outside
$(i+C)\mathbin{\triangle}(j+C)$, the symmetric difference. That set contains six points,
including exactly one of $i,j$, leaving $11-5=6$ choices of $k$.
For nonadjacent pairs the coefficient is one inside the symmetric difference, which has four
points and avoids $i,j$. Including the interchanged rows and the terms of $P,Q$ gives
\[
 2\cdot13^2+2\cdot13\cdot3+2\cdot39(6+4)=1196
\]
terms in a bent cubic invariant under both $\sigma_7$ and multiplication by $3$.

\section{Concluding remarks}\label{sec:conclusion}
Theorem~\ref{thm:all} and the four-variable obstruction in Section~\ref{sec:intro} give the
exact range $n\ge2$. The two constructions use the half-turn $\sigma_n^q$ in different ways.
In an interleaving it exchanges two disjoint copies of the same function. In~\eqref{eq:all}
its fixed space supplies the directions on which we prescribe the slopes. This construction
also works at lengths $11$ and $13$, where no seed exists.

Two more restrictive questions remain. Which splittings in Proposition~\ref{prop:duadic}
admit an odd zero-sum triple cover? For fixed $S$, form a binary matrix with rows indexed
by $S$ and columns by doubling orbits of zero-sum triples. Each entry counts, modulo two,
the triples in a column containing the row element. A cover exists exactly when the all-one
vector lies in the column space. An arithmetic criterion would clarify the range of
Theorem~\ref{thm:duadic}.

Second, can one obtain $\sigma_n$-invariant homogeneous cubic bent functions outside $\MM$
for infinitely many $n$? The interleaving $F_{20}$ of
Section~\ref{sec:small} lies outside $\MM$, while every member of the affine spaces
in Theorem~\ref{thm:all} belongs to it.

\subsection*{Computational supplement}
The repository \url{https://github.com/FreemanSlaughter/CRBSymmetry} includes six programs. The searches of Section~\ref{sec:finite} are implemented in
\texttt{verify\_small.cpp} and \texttt{verify\_seven.cpp}. The script \texttt{verify\_examples.py}
checks the published seeds, the ten-variable equivalence, the ranks of $B_u$, the code
constructions and the \hyperref[app:codes]{appendix}.

The script \texttt{verify\_crb.py} independently expands~\eqref{eq:all} and~\eqref{eq:three-sums},
reproduces Table~\ref{tab:all} and tests~\eqref{eq:slopemap} through $n=9$.
The script \texttt{verify\_overlap.py} checks the operator ranks for every admissible connection
set at $q=5,11,13$ and compares the cyclic families with the multiplier searches.
The program \texttt{verify\_walsh.cpp} computes the full Walsh spectra through $28$ variables.
The proof of Theorem~\ref{thm:all} is independent of these computations.

\appendix[Code parameters at lengths 49 and 73]\label{app:codes}
We give the polynomial conventions and distance checks for the first two rows of
Table~\ref{tab:duadic}.
The distinction between the minimum distance of the dual and its minimum \emph{odd} weight matters
at length $49$.

Both codes in~\eqref{eq:split} are doubly even.
Indeed, self-orthogonality makes $y\mapsto\wt(y)/2\bmod2$ linear on $\Y$.
It is shift-invariant, while the sum of all $q$ shifts of any even word is zero.
Since $q$ is odd, this linear form vanishes.
The same argument applies to $\X$.
Also $\Y^\perp=\Y\oplus\gen{\one}$, so an odd word in the dual has inner product one with every
cyclic shift of itself.
All nonzero residues must occur among the differences of points of its support.
Its weight $w$ therefore satisfies the duadic bound
$w^2-w+1\ge q$~\cite{PlessDuadic,DingPless}.
Thus every odd word in either dual has weight at least nine.

Using the Fourier convention~\eqref{eq:fourier}, choose $\omega$ at lengths $49$ and $73$ to be a
root of $X^{21}+X^{14}+1$ and $X^9+X^7+X^4+X^3+1$, respectively.
Substituting the indicated sets $S$ into~\eqref{eq:generators} gives
\begin{align*}
 g_{Y,49}(X)&=(X+1)(X^3+X+1)(X^{21}+X^7+1),\\
 g_{Y,73}(X)&=X^{37}+X^{34}+X^{32}+X^{30}+X^{29}+X^{27}+X^{26}+X^{22}\\
 &\quad+X^{19}+X^{18}+X^{16}+X^{15}+X^{13}+X^{12}+X^{10}\\
 &\quad+X^5+X^4+X^3+X+1.
\end{align*}
The companion polynomial in either case is $X^{(q+1)/2}g_{Y,q}(X^{-1})$.
These formulas can be checked by reducing $g_{Y,q}(X^r)$ modulo the specified polynomial of $\omega$
for $r\in\{0\}\cup(-S)$.

At length $49$, the set $\{0,21,35,42\}$ supports a word of $\Y$, and $\{0,1,3,7,8,10,21,22,24\}$
supports a word of $\one+\Y$.
At length $73$, a word of $\one+\Y$ has support
\[
 D=\{0,22,24,27,31,37,45,56,57\}.
\]
These assertions follow by testing divisibility by $g_{Y,q}$ of the support polynomial of the even
word or of the complement of the odd word.
Thus the minimum odd weight equals nine at both lengths.
The parameters at length $49$ are $[49,24,4]$ for $\Y$ and $[49,25,4]$ for $\Y^\perp$.

For length $73$, row-reduce the coefficient vectors of $X^i g_{Y,73}(X)$, $0\le i<36$, to obtain the
identity in the first $36$ columns.
This is possible since the original submatrix is triangular with unit diagonal.
Among the $\sum_{j=1}^5\binom{36}{j}=443703$ sums of one to five distinct reduced rows, the smallest
weight is $16$.
A word of weight at most $12$ would have a cyclic shift with at most $\lfloor36\cdot12/73\rfloor=5$
ones in those columns, by averaging over shifts.
Double evenness excludes all other positive weights below $16$.
Thus $\Y$ has parameters $[73,36,16]$ and its dual has parameters $[73,37,9]$.

Two distinct odd words of weight nine intersect in an odd number of coordinates, and their sum has
weight at least $16$.
Their supports must therefore meet in exactly one point.
The $73$ translates of $D$ are distinct and account for $73\binom92=\binom{73}2$ pairs of points,
each exactly once.
No additional weight-nine support is possible.
These supports form the lines of a projective plane of order eight, in agreement with the
duadic-code description in~\cite{PlessDuadic}.

\clearpage
\bibliographystyle{IEEEtran}
\bibliography{archive}
\end{document}